\RequirePackage{fix-cm}
\documentclass[10pt]{article}
\usepackage{anyfontsize}
\usepackage[fontsize=10pt]{fontsize}
\usepackage[utf8]{inputenc}

\usepackage{tikz-cd}
\usepackage{float}
\usepackage{bbm}
\usepackage{adjustbox}
\usepackage{tikz-cd}
\usepackage{amsxtra}
\usepackage{amsmath}
\usepackage{amssymb}
\usepackage{amsfonts}
\usepackage{amscd}
\usepackage{extarrows}
\usepackage{mathtools}
\usepackage[all,2cell]{xy}
\usepackage{amsthm}
\usepackage[shortlabels]{enumitem}
\usepackage[unicode, psdextra]{hyperref}
\usepackage{cleveref}
\usepackage{subfigure}
\usepackage{euscript}
\usepackage[a4paper, margin=3.5cm, marginparwidth=2cm]{geometry}
\usepackage[bbgreekl]{mathbbol}
\usepackage{mathabx}
\usepackage{etoolbox}
\DeclareMathSymbol{\amsSphereS}{\mathord}{AMSb}{83}
\DeclareSymbolFontAlphabet{\originalmathbb}{bbold}
\RenewDocumentCommand{\mathbb}{m}{%
  \ifstrequal{#1}{S}{\amsSphereS}{\originalmathbb{#1}}%
}
\usepackage{graphicx}
\graphicspath{{pics/}}
\usepackage{booktabs}

\usepackage[textsize=tiny, disable]{todonotes}
\setuptodonotes{color=blue!30}
\usepackage{chngcntr}
\counterwithin{figure}{subsection}

\usepackage{xstring} 

\usepackage[toc,page]{appendix}
\usepackage[
maxbibnames=9,
backend=biber,
style=alphabetic,
sorting=nyt,
backref=true
]{biblatex}
\DeclareSourcemap{ 
	\maps[datatype=bibtex, overwrite]{
		\map{
			\step[fieldset=address, null]
			\step[fieldset=location, null]
			\step[fieldset=abstract, null]
			\step[fieldset=doi, null]
			\step[fieldset=issn, null]
			\step[fieldset=isbn, null]
			\step[fieldset=note, null]
			\step[fieldset=urldate, null]
			\step[fieldset=langid, null]
			\step[fieldset=keywords, null]
			\step[fieldset=url, null]
		}
	}
}

\makeatletter
\g@addto@macro\th@definition{\advance\thm@preskip by 4pt\relax}
\makeatother

\theoremstyle{plain}
\theoremstyle{definition}
\usetikzlibrary{decorations.markings}

\numberwithin{equation}{section}
\newtheorem{definition}[equation]{Definition}
\newtheorem{theorem}[equation]{Theorem}
\newtheorem{remark}[equation]{Remark}

\newtheorem{question}[equation]{Question}

\newtheorem{kong}[equation]{}
\newtheorem*{thm*}{Theorem}

\newtheorem{corollary}[equation]{Corollary}
\newtheorem{lemma}[equation]{Lemma}

\newtheorem{proposition}[equation]{Proposition}
\theoremstyle{plain}
\usepackage{array}

\usepackage{xcolor}%
\hypersetup{%
    colorlinks,%
    linkcolor={red},%
    citecolor={red},%
    urlcolor={red!30!black}%
}

\setlist[enumerate,1]{label=(\arabic{*})}
\setlist[enumerate,2]{label=(\alph{*})}
\setlist[enumerate,3]{label=(\roman{*})}

\usepackage{subfiles}

\title{\textbf{When is $K(R)$ a Finite Spectrum?}} 
\author{\href{https://mathxray.github.io/}{\textcolor{black}{Xiangrui Shen}}}
\date{}

\begin{document}

\newcommand{\statelabel}[1]{\label{#1}} 

\newcommand{\pflabel}[1]{\label{5+#1}
    \fbox{\ref{#1}} }

\newcommand{\morphism}[5]{\begin{align*}
   #1: #2  &\ra #3 \\
    #4  &\mapsto #5
\end{align*}}
\newcommand{\op}[1]{\operatorname{#1}}
\newcommand{\cnpart}[1]{#1_{\geq 0}}
\newcommand{\cocnpart}[1]{#1_{\leq 0}}
\newcommand{\maps}[2]{\operatorname{Maps}_{#1}(#2)}
\newcommand{\pn}{\mathbb{P}^n}
\newcommand{\pnn}{\mathbb{P}^n_{nc}}
\newcommand{\an}{\mathbb{A}^n}
\newcommand{\ann}{\mathbb{A}^n_{nc}}
\newcommand{\cat}[1]{\operatorname{#1}}
\newcommand{\Der}{\operatorname{{\mathbb{D} er}}}
\newcommand{\ra}{\operatorname{{\rightarrow}}}
\newcommand{\lra}{\operatorname{{\longrightarrow}}}
\newcommand{\pone}{\mathbb{P}^1}
\newcommand{\aone}{\mathbb{A}^1}
\newcommand{\gm}{\mathbb{G}_m}
\newcommand{\ktk}{k[t]\raf{f}k}
\newcommand{\ktt}{k[t]\raf{f}T}
\newcommand{\rts}{R\raf{f}S}
\newcommand{\lraf}[1]{\stackrel{#1}{\lra}}
\newcommand{\raf}[1]{\stackrel{#1}{\ra}}
\newcommand{\dpt}{\mathop{\otimes}\limits_{R}^{\mathbb{L}}}
\newcommand{\ncf}[1]{\Omega_{\mathrm{nc}}^{1}(#1)}

\newcommand{\der}[1]{\textbf{Der}(#1)}
\newcommand{\derr}[1]{\textbf{Der}_R(#1)}

\newcommand{\dfib}[1]{\cat{dfib}_{\cat{#1}}}
\newcommand{\dfibs}{\rder_{S}}

\newcommand{\psigma}{\mathcal{P}_{\Sigma}}

\newcommand{\adjun}[2]{
\[\begin{tikzcd}[ampersand replacement=\&,cramped]
	#1 \& #2
	\arrow[""{name=0, anchor=center, inner sep=0}, shift left=2, from=1-1, to=1-2]
	\arrow[""{name=1, anchor=center, inner sep=0}, shift left=2, from=1-2, to=1-1]
	\arrow["\dashv"{anchor=center, rotate=-90}, draw=none, from=0, to=1]
\end{tikzcd}\]}

\newcommand{\adjunloc}[2]{
\[\begin{tikzcd}[ampersand replacement=\&,cramped]
	#1 \& #2
	\arrow[""{name=0, anchor=center, inner sep=0}, shift left=2, from=1-1, to=1-2]
	\arrow[""{name=1, anchor=center, inner sep=0}, shift left=2, hook', from=1-2, to=1-1]
	\arrow["\dashv"{anchor=center, rotate=-90}, draw=none, from=0, to=1]
\end{tikzcd}\]}

\newcommand{\pull}[3]{\cat{#1} \mathop{\times}\limits_{\cat{#3}}\cat{#2}}

\newcommand{\hz}[1]{\mathrm{H_{0}}(#1)}
\newcommand{\ho}[1]{\mathrm{H_{1}}(#1)}
\newcommand{\htwo}[1]{\mathrm{H_{2}}(#1)}

\newcommand{\hzc}[1]{\mathrm{H^{0}}(#1)}
\newcommand{\hoc}[1]{\mathrm{H^{1}}(#1)}
\newcommand{\htwoc}[1]{\mathrm{H^{2}}(#1)}

\newcommand{\hhtwo}[1]{\mathrm{HH_{2}(#1)}}
\newcommand{\hhtwoc}[1]{\mathrm{HH^{2}(#1)}}
\newcommand{\hhoc}[1]{\mathrm{HH^{1}(#1)}}
\newcommand{\hhzc}[1]{\mathrm{HH}^{0}(#1)}
\newcommand{\hho}[1]{\mathrm{HH_{1}(#1)}}
\newcommand{\hhz}[1]{\mathrm{HH_{0}(#1)}}
\newcommand{\hhc}[1]{\mathbf{HH}^{*}(\cat{#1})}

\newcommand{\hhsc}[1]{\mathrm{HH_{sm}^{*}}(#1)}
\newcommand{\hhs}[1]{\mathrm{HH^{sm}_{*}}(#1)}
\newcommand{\hcm}[1]{\mathbf{HC}_{*}^{-}(\cat{#1})}
\newcommand{\hh}[1]{\mathbf{HH}_{*}(\cat{#1})}
\newcommand{\rhh}{\hhc{R\ra S}}
\newcommand{\ctd}{C\raf{F} D}
\newcommand{\cy}{Calabi-Yau}
\newcommand{\qis}{\stackrel{\sim}{\longrightarrow}}
\newcommand{\ef}{\mathrm{End(f)}}
\newcommand{\fib}[1]{\cat{fib}_{\cat{#1}}}
\newcommand{\repd}{\mathrm{Rep}_{\mathbf d}(\kq)}
\newcommand{\prl}{\db{Pr}^{\cat{L}}}
\newcommand{\li}[1]{\mathop{\operatorname{lim}}\limits_{#1}}
\newcommand{\coli}[1]{\mathop{\operatorname{colim}}\limits_{#1}}

\newcommand*{\fullref}[1]{\hyperref[{#1}]{\autoref*{#1} \nameref*{#1}}}
\newcommand{\db}[1]{\makebox[0pt][l]{\textbf{#1}}\textbf{#1}}
\newcommand{\doublebold}[1]{%
  \sbox0{\textbf{#1}}
  \makebox[0pt][l]{\hspace{-0.13em}\usebox{0}}
  \textbf{#1}
}

\newcommand{\pullb}[4]{\xymatrix{
#1 \ar[d] \ar[r] &#2 \ar[d]\\
#3 \ar[r] & #4 }}

\newcommand{\sudo}[3]{\xymatrix{\cat{#3[-1]}\ar[r]\ar[d]&\fib{#2} \ar[d]\ar[r] &\cat{#1}\ar[d]\\ \fib{#1}\ar[d]\ar[r]
&\cat{#1} \mathop{\times}\limits_{\cat{#3}}\cat{#2} \ar[d] \ar[r] &\cat{#1}\ar[d]\\
\cat{#2}\ar[r]&\cat{#2} \ar[r] &0 }}

\newcommand{\sudor}[4]{\xymatrix{\cat{#3[-1]}\ar[r]\ar[d]&\fib{#2} \ar[d]\ar[r] &\cat{#1}\ar[d]\\ \fib{#1}\ar[d]\ar[r]
& #4 \ar[d] \ar[r] &\cat{#1}\ar[d]\\
\cat{#2}\ar[r]&\cat{#2} \ar[r] &0 }}
\newcommand{\aut}[1]{\text{Aut}_{\varepsilon}(#1)}
\newcommand{\A}{\textbf{A}}
\newcommand{\xym}[1]{\xymatrix{#1}}
\newcommand{\rh}{\text{RHom}}
\newcommand{\rhc}[2]{\text{Hom}_{#1}(#2)}
\newcommand{\la}{\text{Lincat}_{\cat A}}
\newcommand{\ha}{\underline{\text{Hom}}}
\newcommand{\rcirc}{\lhd}
\newcommand{\lcd}{\cat{Pr^{dual}_{\textbf{A}}}}
\newcommand{\idn}[1]{\id{\cat{C}}^{\cat{E_{#1}}}}
\newcommand{\hhn}[1]{\mathrm{HH}_{*}^{\cat{E_{#1}}}(\cat{C})}
\newcommand{\hhnc}[1]{\mathrm{HH}^{*}_{\cat{E_{#1}}}(\cat{C})}
\newcommand{\en}[1]{\underline{\text{End}}_{\cat{#1}}}
\newcommand{\hm}[2]{\text{Hom}_{\cat{#1}}(\cat{#2})}
\newcommand{\hmf}[2]{\text{Fun}_{\cat{#1}}(\cat{#2})}
\newcommand{\cotan}[1]{\mathbb{L}_{#1}}
\newcommand{\hmlf}[2]{\text{Fun}^{L}_{\cat{#1}}(\cat{#2})}
\newcommand{\pq}{\textbf{p}_Q}
\newcommand{\kq}{k \overline{Q}}
\newcommand{\nq}{\mathfrak{n}_{Q}}
\newcommand{\comm}{\cat{Comm^{\otimes}}}
\newcommand{\ena}{\underline{\text{End}}_{\textbf{A}}}
\newcommand{\opn}[1]{\mathcal{O}^{\otimes}_{\langle #1\rangle}}
\newcommand{\alg}[1]{\cat{Alg}(\cat{#1})}
\newcommand{\calg}[1]{\cat{CAlg}(\cat{#1})}
\newcommand{\algo}{\text{Alg}_{\mathcal{O}}(\cat{C})}
\newcommand{\wqo}[1]{\infty\text{-operad } \mathcal{#1}}
\newcommand{\wqop}{\infty\text{-operad}} 
\newcommand{\wqc}{\infty\text{-category}} 
\newcommand{\wq}[1]{\infty\text{-category } \cat{#1}}
\newcommand{\inc}{\cat{Cat_{\infty}}}
\newcommand{\incp}{\cat{Cat_{Prs}}}
\newcommand{\plc}{\cat{Pr^{L,\omega}_{st}}}
\newcommand{\pllc}{\cat{Pr^{LL,\omega}_{st}}}
\newcommand{\pl}{\cat{Pr^L}}
\newcommand{\pll}{\cat{Pr^{LL}_{st}}}
\newcommand{\plp}{\cat{Pr^L_{*}}}
\newcommand{\pls}{\cat{Pr^{L}_{st}}}
\newcommand{\plps}{\cat{Pr^{L}_{ps}}}
\newcommand{\pld}{\cat{Pr^{dual}_{st}}}
\newcommand{\lca}{\cat{Pr^{L}_{\textbf{A}}}}
\newcommand{\lcatwo}{\cat{LinCat_{A}^{2\text{-}cat}}}

\newcommand{\calk}[1]{\cat{Calk(#1)}}

\newcommand{\lcad}{\cat{LinCat_{A}^{dual}}}
\newcommand{\lcac}{\cat{LinCat_{A}^{cg}}}
\newcommand{\lc}[1]{\cat{LinCat_{#1}}}
\newcommand{\dg}[1]{\cat{DGCat_{#1}}}
\newcommand{\rtp}{\mathop{\otimes}\limits_{\textbf{A}} }

\newcommand{\er}{\cat{E_{\infty}}\text{-ring spectrum}}
\newcommand{\ers}{\cat{E_{\infty}}\text{-ring spectra}}
\newcommand{\e}{\cat{E_{\infty}}}
\newcommand{\ea}{\cat{E_{\infty}}\text{-algebra}}
\newcommand{\mods}[1]{\cat{#1\text{-}Mod}}
\newcommand{\id}[1]{\cat{Id}_{#1}}
\newcommand{\idd}[1]{\cat{Id}^!_{#1}}
\newcommand{\ids}[1]{\cat{Id}^{\vee}_{#1}}

\newcommand{\cilc}{\cat{C} \in \lc{A}}

\newcommand{\cond}[1]{\cat{Cond(#1)}}
\newcommand{\comdig}[4]{\xymatrix{\cat{#1} \ar[r]\ar[d] & \cat{#2}\ar[d] \\ \cat{#3} \ar[r] & \cat{#4 } }}

\newcommand{\aff}{\cat{Aff}}
\newcommand{\cdga}[1]{\calg{{#1}^{\leq 0}}}

\newcommand{\aaff}{\cat{Aff^{A}}}

\newcommand{\psk}{\cat{Prstk}}
\newcommand{\apsk}{\cat{Prstk^{A}}}
\newcommand{\yina}{\mathcal{Y}\in \apsk}   
\newcommand{\nco}[2]{\cat{^{\leq #1} #2}}
\newcommand{\evcoa}{^{<\infty}\aaff}
\newcommand{\evcop}{^{<\infty}\apsk}
\newcommand{\aafft}{\cat{Aff^{A}_{ft}}}
\newcommand{\laft}{\cat{Prstk^{A}_{laft}}}
\newcommand{\qcy}{\qc{\mathcal{Y}}}
\newcommand{\qc}[1]{\cat{QCoh(#1)}}
\newcommand{\perf}[1]{\cat{Perf(\mathcal{#1)}}}
\newcommand{\nuc}[1]{\cat{Nuc(\mathcal{#1)}}}
\newcommand{\spe}[1]{\cat{Spec}(#1)}
\newcommand{\avp}{\cat{A}\text{-valued prestack}}
\newcommand{\mdc}{\mathcal{M}_{\cat{C}}}
\newcommand{\mds}[1]{\mathcal{M}_{\cat{C}}}
\newcommand{\my}{\mathcal{Y}}
\newcommand{\intwo}{(\infty,2)\text{-category}}

\newenvironment{conjecture}{%
  \patchcmd{\theorem}{Theorem}{Conjecture}{}{}%
  \begin{theorem}%
}{\end{theorem}}

\maketitle

\begin{abstract}
We prove that for a commutative ring spectrum $R$, if algebraic $K$-theory $K(R)$ is a finite spectrum, $R$ must be zero. As an application, the proper localizing motives category is trivial.
\end{abstract}
\begingroup
\hypersetup{linkcolor={blue!70!black}}
\tableofcontents
\endgroup

\listoftodos
\noindent\strut\par
\setlength{\emergencystretch}{3em}

\section{Introduction}
\label{Introduction}

It's well-known that the nonconnective algebraic $K$-theory is a localizing
invariant in the sense of \cite{BlumbergGepnerTabuada2014Uniqueness}.
That is, it defines a functor
\[
  K\colon\mathrm{Cat}^{\mathrm{perf}}_{\infty}
  \longrightarrow\mathrm{Sp}
\]
which preserves filtered colimits and sends exact sequences
of stable $\infty$-categories to cofiber sequences of spectra.
Here $\mathrm{Cat}^{\mathrm{perf}}_{\infty}$ denotes the $\infty$-category of small idempotent-complete stable $\infty$-categories and exact functors, and $\mathrm{Sp}$ denotes the $\infty$-category of spectra.

For a commutative ring spectra $R$, we write $K(R)=K(\operatorname{Perf}(R))$, where $\operatorname{Perf}(R)$ is the $\infty$-category of perfect $R$-modules.

A great deal of effort has gone into computing the homotopy groups $K_i(R)=\pi_i K(R)$.
Classical examples include Quillen's computation of the $K$-groups of finite fields
\cite{Quillen1972FiniteFields} and Borel's determination of the ranks of the higher
$K$-groups of rings of integers in number fields \cite{Borel1974Stable}.
For the sphere spectrum, Blumberg and Mandell \cite{BlumbergMandell2019Sphere}
described the odd-primary torsion in $K_*(\mathbb S)$.
More recently, Antieau, Krause and Nikolaus \cite{AntieauKrauseNikolaus2024KTheory}
developed an algorithm for computing the $K$-groups of $\mathbb Z/p^n$ using prismatic cohomology.

Computations have also suggested a different way of looking at $K(R)$.
In their study of the algebraic $K$-theory of the $p$-complete connective Adams summand
for $p\geq 5$, Ausoni and Rognes \cite{AusoniRognes2002}
observed the emergence of $v_2$-periodicity from a ring spectrum of chromatic height one.
This provided evidence for the conjecture that algebraic $K$-theory increases chromatic height by one,
a phenomenon known as \emph{chromatic redshift}.
We now know that if $R$ has finite chromatic height $n\geq 0$ at a prime $p$,
then $K(R)$ has height $n+1$ at $p$ \cite{BSY2022Nullstellensatz}
(see also \cite{LandMathewMeierTamme2024Purity}).

But in general, it is difficult to say much about the spectrum $K(R)$ itself without further assumptions on $R$. Here is a simple and natural question we can ask:

\begin{question}
 Is $K(R)$ a finite spectrum ?
\end{question}

We call a spectrum $X$ finite if it is compact in $\mathrm{Sp}$, that is, if $X\in\mathrm{Sp}^{\omega}$. Let us first try $R=\mathrm{ku}$, the connective complex $K$-theory spectrum. It inherits its commutative ring structure from the periodic complex $K$-theory spectrum $\mathrm{KU}$ by taking the connective cover. Ausoni and Rognes \cite{AusoniRognes2012} showed that
\[
  K_{4d+1}(\mathrm{ku})_{\mathbb Q}\cong\mathbb Q^2\qquad(d\geq 1)
\]
Since the rational homotopy groups of a finite spectrum eventually vanish (see Lemma~\ref{finitespectrarationalhomotopy}), $K(\mathrm{ku})$ cannot be finite.

Since $\mathrm{ku}$ itself is not a finite spectrum either, we can ask what if $R$ itself is finite? For the sphere spectrum $\mathbb S$, we have
$K_{4d+1}(\mathbb S)_{\mathbb Q}\cong\mathbb Q$ for every $d\geq 1$
(see the proof of Proposition~\ref{Nonfiniteness for nonzero rationalization}).
Thus the same argument shows that even $K(\mathbb S)$ fails to be finite.

Our main result shows that this phenomenon occurs in general.

\begingroup
\renewcommand{\theequation}{A}
\begin{theorem}[Theorem~\ref{detectionathighheights}]\label{maintheorem}
Let $R$ be a commutative ring spectrum.
\[
  K(R)\in\mathrm{Sp}^{\omega}\quad\Longleftrightarrow\quad R\simeq 0
\]
\end{theorem}
\endgroup

Both computation and chromatic homotopy studies of $K$-theory discussed above enter the proof of Theorem~\ref{maintheorem}.
When $R_{\mathbb Q}\not\simeq 0$, we show that the rational Borel classes of the sphere survive in $K(R)_{\mathbb Q}$ (Section~\ref{The case of nonzero rationalization}).
When $R_{\mathbb Q}\simeq 0$, we use Morava $K$-theory to detect.  (Section~\ref{The case of zero rationalization}).

One can also view Theorem~\ref{maintheorem} from the perspective
of the realization problem.
Ramzi, Sosnilo and Winges \cite{RamziSosniloWinges2024EverySpectrum}
proved that every spectrum can be realized as the nonconnective
$K$-theory of a small idempotent-complete stable $\infty$-category.
Given a non-zero finite spectrum $X$, it is then natural to ask what kind of
stable $\infty$-category $\mathcal C$ one can choose so that
\[
  K(\mathcal C)\simeq X
\]
Theorem~\ref{maintheorem} tells us that we can never take $\mathcal C=\operatorname{Perf}(R)$
for a commutative ring spectrum $R$.

In Section~\ref{Properness of the category of localizing motives}, we apply Theorem~\ref{maintheorem} to localizing motives (Corollary~\ref{propernessoflocalizingmotives}).

\begingroup
\renewcommand{\theequation}{B}
\begin{theorem}\label{motivescriterion}
Let $R$ be a commutative ring spectrum.
\[
  \mathrm{Mot}^{\mathrm{loc}}_R\text{ is proper over }\mathrm{Sp}
  \quad\Longleftrightarrow\quad R\simeq 0
\]
\end{theorem}
\endgroup

\smallskip
\noindent\textbf{Convention.} By a slight abuse of notation, we use $R$ to denote both an ordinary ring and its associated Eilenberg--Mac Lane ring spectrum $HR$. The intended meaning will be clear from the context. And all the categories means $\infty$-categories.

\smallskip
\noindent\textbf{Acknowledgments.} I thank Chris Brav and Jingbang Guo for helpful discussions.
I am particularly grateful to Yuwen Gu for pointing out an error during my presentation of the proof and for providing a counterexample. The error has been corrected in the text.

\smallskip
\noindent\textbf{Use of AI.} I used GPT to assist with this work, including discussing the proofs, searching the literature, and organizing references.

\section{Nonvanishing of Rational Classes}\label{The case of nonzero rationalization}

Our goal in this section is to prove that if $R_{\mathbb Q}\not\simeq 0$, then $K(R)\notin\mathrm{Sp}^{\omega}$. We first recall a necessary condition for a spectrum to be finite.

\begingroup
\renewcommand{\theequation}{\arabic{equation}}
\begin{lemma}\label{finitespectrarationalhomotopy}
Let $X\in\mathrm{Sp}^{\omega}$. Then $\pi_i(X)\otimes\mathbb Q=0$ for large $i$.
\end{lemma}
\endgroup

\begin{proof}
Recall that $\mathrm{Sp}^{\omega}=\operatorname{Perf}(\mathbb S)$. Since extension of scalars preserves perfect modules, we have
\[
  X\otimes_{\mathbb S}\mathbb Q
  \in\operatorname{Perf}(\mathbb Q)
\]
Every perfect complex over $\mathbb Q$ is represented by a bounded complex of finite-dimensional $\mathbb Q$-vector spaces. Thus the homotopy groups of $X\otimes_{\mathbb S}\mathbb Q$ are finite-dimensional and vanish outside finitely many degrees, thus we have:
\[
  \pi_i(X)\otimes_{\mathbb Z}\mathbb Q
  = \pi_i(X\otimes_{\mathbb S}\mathbb Q)
\]
It follows that $\pi_i(X)\otimes_{\mathbb Z}\mathbb Q=0$ for $|i|\gg 0$.
\end{proof}

\begin{proposition}\label{Nonfiniteness for nonzero rationalization}
Let $R$ be a commutative ring spectrum. If $R_{\mathbb Q}\not\simeq 0$, then $K(R)\notin\mathrm{Sp}^{\omega}$.
\end{proposition}

\begin{proof}
To prove $K(R)\notin\mathrm{Sp}^{\omega}$, by Lemma~\ref{finitespectrarationalhomotopy}, it suffices to show that
\[
  K_i(R)_{\mathbb Q}\neq 0\qquad\text{for large }i
\]
Here we write $K_i(-)_{\mathbb Q}=K_i(-)\otimes_{\mathbb Z}\mathbb Q$. For $d\geq 2$, consider the commutative square obtained by rationalizing the unit $\mathbb S\to R$ and applying $K_d(-)_{\mathbb Q}$:
\begin{equation}\label{unitrationalizationsquare}
  \begin{tikzcd}[column sep=huge]
    K_d(\mathbb S)_{\mathbb Q} \arrow[r] \arrow[d]
      & K_d(R)_{\mathbb Q} \arrow[d] \\
    K_d(\mathbb Q)_{\mathbb Q} \arrow[r]
      & K_d(R_{\mathbb Q})_{\mathbb Q}
  \end{tikzcd}
\end{equation}
The left vertical map is obtained by the following composition, we claim it's an isomorphism.
\[
  K_d(\mathbb S)_{\mathbb Q}
  \longrightarrow K_d(\mathbb Z)_{\mathbb Q}
  \longrightarrow K_d(\mathbb Q)_{\mathbb Q}.
\]

The map $\mathbb S\to\mathbb Z$ induces an
isomorphism on $\pi_0$ and also a rational equivalence. Hence, by Waldhausen's theorem \cite[Proposition~2.2]{Waldhausen1978}
(see also \cite[\S~2.3]{AusoniRognes2012}),
the induced map
\[
  K_d(\mathbb S)_{\mathbb Q}
  \longrightarrow K_d(\mathbb Z)_{\mathbb Q}
\]
is an isomorphism for every $d\geq 1$.

For the second map, Quillen's localization sequence \cite[(V.6.6)]{Weibel2013KBook} gives an exact sequence
\[
  \cdots \longrightarrow \bigoplus_p K_d(\mathbb F_p)
  \longrightarrow K_d(\mathbb Z)
  \xrightarrow{} K_d(\mathbb Q)
  \xrightarrow{} \bigoplus_p K_{d-1}(\mathbb F_p)
  \longrightarrow \cdots
\]
where $p$ runs over all primes.
By Quillen's computation \cite{Quillen1972FiniteFields}, for every $i\geq 1$ we have
\[
  K_{2i}(\mathbb F_p)=0,\qquad
  K_{2i-1}(\mathbb F_p)\cong\mathbb Z/(p^i-1)\mathbb Z
\]

Tensoring $-\otimes_{\mathbb Z}\mathbb Q$ kills these torsion groups, therefore gives an isomorphism
\[
  K_d(\mathbb Z)_{\mathbb Q}
  \xrightarrow{} K_d(\mathbb Q)_{\mathbb Q}
\]

Since $R_{\mathbb Q}$ is a nonzero commutative $\mathbb Q$-algebra spectrum, Lemma~\ref{Injectivity on rational K groups for nonzero rational algebras} below shows that the bottom horizontal map is injective. From the commutative diagram, the top horizontal map
\[
  K_d(\mathbb S)_{\mathbb Q}\longrightarrow K_d(R)_{\mathbb Q}
\]
is injective as well. Now take $d=4m+1$ with $m\geq 1$. The isomorphism on the left and Borel's rank theorem \cite[Theorem~IV.1.18]{Weibel2013KBook} give
\[
  K_{4m+1}(\mathbb S)_{\mathbb Q}
  \cong K_{4m+1}(\mathbb Q)_{\mathbb Q}\cong\mathbb Q.
\]
It follows that $K_{4m+1}(R)_{\mathbb Q}\neq 0$ for every $m\geq 1$. Hence $K(R)$ is not a finite spectrum.
\end{proof}

It remains to prove that the bottom horizontal map in~\eqref{unitrationalizationsquare} is injective.

\begin{lemma}\label{Injectivity on rational K groups for nonzero rational algebras}
Let $A$ be a nonzero commutative $\mathbb Q$-algebra spectrum. Then the natural map
\[
  K_i(\mathbb Q)_{\mathbb Q}\longrightarrow K_i(A)_{\mathbb Q}
\]
is injective for every $i\in\mathbb Z$.
\end{lemma}

\begin{proof}
By the chromatic Nullstellensatz \cite[Corollary~5.2]{BSY2022Nullstellensatz}, every nonzero commutative $T(n)$-local spectrum $B\in\operatorname{CAlg}(\mathrm{Sp}_{T(n)})$ admits a map
\[
  B\longrightarrow E_n(L)
\]
in $\operatorname{CAlg}(\mathrm{Sp}_{T(n)})$, where $E_n(L)$ is the height-$n$ Lubin--Tate spectrum associated to an algebraically closed field $L$. We need only the case $n=0$. In this case
\[
  \mathrm{Sp}_{T(0)}\simeq\mathrm{Sp}_{\mathbb Q}\simeq\operatorname{Mod}_{\mathbb Q},
  \qquad E_0(L)\simeq L[u^{\pm1}],\quad |u|=2,
\]
where $L$ has characteristic zero. Thus every nonzero commutative $\mathbb Q$-algebra spectrum $A$ admits a map of $\mathbb Q$-algebras
\begin{equation}
  A\longrightarrow L[u^{\pm1}]
\end{equation}

Choose a map $A\to L[u^{\pm1}]$ as above, since it is a map of $\mathbb Q$-algebras, applying $K_i(-)_{\mathbb Q}$ gives a commutative square
\[
  \begin{tikzcd}[column sep=huge]
    K_i(\mathbb Q)_{\mathbb Q} \arrow[r] \arrow[d] & K_i(A)_{\mathbb Q} \arrow[d] \\
    K_i(L)_{\mathbb Q} \arrow[r] & K_i(L[u^{\pm1}])_{\mathbb Q}
  \end{tikzcd}
\]
The left vertical map is injective since field extensions induce injections on rational
$K$-groups \cite[Lemma~8.12]{CortinasThom2012}. To prove the injectivity of the bottom horizontal map:

Let $\mathcal C$ be a small idempotent complete stable $\infty$-category with the $\mathbb N$-action generated by $\Sigma^2$. By the twisted Bass--Heller--Swan decomposition \cite[Theorem~3.15]{KirsteinKremer2024Twisted}, we have
\[
  \begin{aligned}
    K(\mathcal C_{h\mathbb N})
    &\simeq K(\mathcal C)_{h\mathbb N}\oplus N \\
    &\simeq K(\mathcal C)\oplus\Sigma K(\mathcal C)\oplus N
  \end{aligned}
\]
for some spectrum $N$. Take $\mathcal C=\operatorname{Perf}(L)$. By \cite[Example~5.4]{KirsteinKremer2024Twisted}, there is an equivalence
\[
  \operatorname{Perf}(L)_{h\mathbb N}\simeq\operatorname{Perf}(L[u^{\pm1}]),\qquad |u|=2
\]

 The above decomposition shows \(K_i(L)\) is a direct summand of \(K_i(L[u^{\pm1}])\), thus $K_i(L)\to K_i(L[u^{\pm1}])$ is injective for every $i\in\mathbb Z$.

 Now we know the left vertical map and the bottom horizontal map in the square are injective, hence the top horizontal map is also injective.
\end{proof}

\begin{corollary}
Let $R$ be a commutative ring spectrum with $R_{\mathbb Q}\not\simeq 0$.
Then for every integer $d\geq 1$, the group $K_{4d+1}(R)$ contains an element of infinite order.
\end{corollary}

\begin{proof}
The proof of Proposition~\ref{Nonfiniteness for nonzero rationalization} shows that
$K_{4d+1}(R)\otimes_{\mathbb Z}\mathbb Q\neq 0$ for every $d\geq 1$.
If every element of $K_{4d+1}(R)$ had finite order, this tensor product would vanish.
\end{proof}

We end this section by giving a criterion for $R_{\mathbb Q}\not\simeq 0$:
\begin{proposition}\label{borelclassdetection}
Let $R$ be a commutative ring spectrum and fix an integer $d\geq 1$.
The following conditions are equivalent.
\begin{enumerate}[itemsep=0pt]
  \item\label{nonzerorationalization} $R_{\mathbb Q}\not\simeq 0$.
  \item\label{unitinboreldegree} The unit $\mathbb S\to R$ induces a nonzero map
  \[
    K_{4d+1}(\mathbb S)_{\mathbb Q}\longrightarrow K_{4d+1}(R)_{\mathbb Q}
  \]
  \item\label{unitinpositivedegree} For some integer $i>0$, the unit induces a nonzero map
  \[
    K_i(\mathbb S)_{\mathbb Q}\longrightarrow K_i(R)_{\mathbb Q}
  \]
\end{enumerate}
\end{proposition}

\begin{proof}
{\hypersetup{linkcolor=black}\ref{nonzerorationalization}~$\Rightarrow$~\ref{unitinboreldegree}}.
The proof of Proposition~\ref{Nonfiniteness for nonzero rationalization}
shows that the map in degree $4d+1$ is injective and that its source is
isomorphic to $\mathbb Q$.

\smallskip
\noindent{\hypersetup{linkcolor=black}\ref{unitinboreldegree}~$\Rightarrow$~\ref{unitinpositivedegree}}.
Take $i=4d+1$.

\smallskip
\noindent{\hypersetup{linkcolor=black}\ref{unitinpositivedegree}~$\Rightarrow$~\ref{nonzerorationalization}}.
Suppose that $R_{\mathbb Q}\simeq 0$. We show that the unit induces the zero map
on rational $K$-groups in every positive degree.
Since the sphere spectrum $\mathbb S$ is connective, the unit of $R$ factors
through the connective cover of $R$
\[
  \mathbb S\longrightarrow\tau_{\geq 0}R\longrightarrow R
\]
Fix $i>0$. Applying $K_i(-)_{\mathbb Q}$ gives
\[
  K_i(\mathbb S)_{\mathbb Q}
  \xrightarrow{\alpha} K_i(\tau_{\geq 0}R)_{\mathbb Q}
  \xrightarrow{\beta} K_i(R)_{\mathbb Q}
\]
To show that $\beta\circ\alpha=0$, it suffices to prove that $\alpha=0$.

Consider the truncation $\tau_{\geq 0}R\to\pi_0R$. It induces the identity on
$\pi_0$. Since $R_{\mathbb Q}\simeq 0$, we have
\[
  \pi_j(R)\otimes_{\mathbb Z}\mathbb Q=0\qquad\text{for all }j\in\mathbb Z
\]
Both the source and the target of
\[
  (\tau_{\geq 0}R)_{\mathbb Q}\longrightarrow(H\pi_0R)_{\mathbb Q}
\]
are zero, so the truncation is a rational equivalence between connective ring spectra.
By Waldhausen's theorem \cite[Proposition~2.2]{Waldhausen1978}
, the vertical map in the following
commutative triangle is an isomorphism
\[
  \begin{tikzcd}[column sep=huge]
    K_i(\mathbb S)_{\mathbb Q} \arrow[r,"\alpha"] \arrow[dr]
      & K_i(\tau_{\geq 0}R)_{\mathbb Q} \arrow[d,"\cong"] \\
      & K_i(\pi_0R)_{\mathbb Q}
  \end{tikzcd}
\]
It remains to show that the diagonal map, induced by the unit of $\pi_0R$, is zero.

Since $\pi_0R\otimes_{\mathbb Z}\mathbb Q=0$, We know the $\pi_0R$ is a torsion group.
In particular, $N\cdot 1=0$ in $\pi_0R$ for some integer $N\geq 2$.
Thus the kernel of the ring homomorphism
\[
  \begin{aligned}
    \mathbb Z&\longrightarrow\pi_0R\\
    a&\longmapsto a\cdot 1
  \end{aligned}
\]
contains $N\mathbb Z$. Hence this homomorphism factors as
\[
  \mathbb Z\longrightarrow\mathbb Z/N\longrightarrow\pi_0R
\]
 We therefore obtain a commutative square
\[
  \begin{tikzcd}[column sep=huge]
    K_i(\mathbb S)_{\mathbb Q} \arrow[r,"\alpha"] \arrow[d]
      & K_i(\tau_{\geq 0}R)_{\mathbb Q} \arrow[d,"\cong"] \\
    K_i(\mathbb Z/N)_{\mathbb Q} \arrow[r]
      & K_i(\pi_0R)_{\mathbb Q}
  \end{tikzcd}
\]
Since $\mathbb Z/N$ is a finite ring and $i>0$, Kuku's theorem
\cite[Proposition~IV.1.16]{Weibel2013KBook} implies that $K_i(\mathbb Z/N)$
is finite. Thus the lower left group vanishes, so the diagonal map in the
triangle is zero. It follows that $\alpha=0$ and hence $\beta\circ\alpha=0$.
\end{proof}

\begin{remark}
The proof of Proposition~\ref{borelclassdetection} gives a stronger statement.
For every $i>0$, the map induced by the unit
\[
  K_i(\mathbb S)_{\mathbb Q}\longrightarrow K_i(R)_{\mathbb Q}
\]
is injective if $R_{\mathbb Q}\not\simeq 0$ and zero if $R_{\mathbb Q}\simeq 0$.
In the first case, the proof of Proposition~\ref{Nonfiniteness for nonzero rationalization}
applies for $i\geq 2$, and $K_1(\mathbb S)_{\mathbb Q}\cong K_1(\mathbb Z)_{\mathbb Q}=0$.
In the second case, even the map to $K_i(\tau_{\geq 0}R)_{\mathbb Q}$ is zero.
\end{remark}

\section{Detection by Morava \texorpdfstring{$K$}{K}-Theory}
\label{The case of zero rationalization}

We now consider the case $R_{\mathbb Q}\simeq 0$. For a prime $p$, let $K_p(n)$
denote Morava $K$-theory of height $n$ at $p$, with $K_p(0)=\mathbb Q$. The proof is short, provided we count each deep theorem as a single line.
Combining Hahn's theorem with a result of Land--Mathew--Meier--Tamme,
we show that $K_p(n)\otimes K(R)\simeq 0$ for every prime $p$ and every $n\geq 2$.
No nonzero finite spectrum has this property.

\begin{remark}\label{moravavanishingdirections}
Fix a prime $p$. For a finite spectrum $X$, Ravenel
\cite[Theorem~2.11]{Ravenel1984Localization} proved that
\[
  K_p(n)\otimes X\simeq 0
  \quad\Longrightarrow\quad K_p(n-1)\otimes X\simeq 0
  \qquad(n\geq 1)
\]
For $\ers$, the implication goes in the opposite direction.
Indeed, Hahn \cite[Theorem~1.1]{Hahn2022Bousfield} proved that for any
$\er$ $R$,
\[
  K_p(n)\otimes R\simeq 0
  \quad\Longrightarrow\quad K_p(n+1)\otimes R\simeq 0
  \qquad(n\geq 0)
\]
Since $K(R)$ is also a $\ers$  we will use the latter result at height zero in Proposition~\ref{chromaticvanishing}
\end{remark}

We next recall two results of Land--Mathew--Meier--Tamme.
\begin{theorem}\label{telescopicvanishingandmoravaacyclicity}
Fix a prime $p$ and an integer $n\geq 1$. Let $T_p(n)$ denote the telescope
of a $v_n$-self map of a finite $p$-local spectrum of type $n$.
\begin{enumerate}[itemsep=0pt]
  \item\label{telescopicvanishingforalgebraicktheory} \cite[Corollary~4.3]{LandMathewMeierTamme2024Purity}
  Let $A$ be a commutative ring spectrum. Then
  \[
    T_p(n)\otimes A\simeq 0
    \quad\Longrightarrow\quad
    T_p(m)\otimes K(A)\simeq 0
    \qquad\text{for all }m>n
  \]
  \item\label{moravaandtelescopeacyclicity} \cite[Lemma~2.3]{LandMathewMeierTamme2024Purity}
  For any ring spectrum $X$, we have
  \[
    T_p(n)\otimes X\simeq 0
    \quad\Longleftrightarrow\quad
    K_p(n)\otimes X\simeq 0
  \]
\end{enumerate}
\end{theorem}

Combine these two, we find for commutative ring spectrum $R$, we have:
\begin{equation}\label{moravavanishingforalgebraicktheory}
  K_p(n)\otimes R\simeq 0
  \quad\Longrightarrow\quad
  K_p(m)\otimes K(R)\simeq 0
  \qquad\text{for all }m>n
\end{equation}

\begin{proposition}\label{chromaticvanishing}
Let $R$ be a nonzero commutative ring spectrum. If $R_{\mathbb Q}\simeq 0$,
then~${K(R)\notin\mathrm{Sp}^{\omega}}$.
\end{proposition}

\begin{proof}
For every prime $p$, we have $K_p(0)\otimes R\simeq R_{\mathbb Q}\simeq 0$.
Since $R$ is a commutative ring spectrum, Hahn's theorem
(Remark~\ref{moravavanishingdirections}) gives $K_p(1)\otimes R\simeq 0$.
Applying~\eqref{moravavanishingforalgebraicktheory}, we obtain
\[
  K_p(m)\otimes K(R)\simeq 0\qquad\text{for every prime }p\text{ and every }m\geq 2
\]

Suppose that $K(R)$ is finite. Choose a prime $p$ such that
$K(R)_{(p)}\not\simeq 0$. Then $K(R)_{(p)}$ is a nonzero finite
$p$-local spectrum. By
\cite[Remark~5]{Lurie2010ThickSubcategories} (see also
\cite[Lemma~2.1(i)]{HopkinsSmith1998Nilpotence}), we have
\[
  K_p(m)\otimes K(R)_{(p)}\not\simeq 0\qquad\text{for all sufficiently large }m
\]
Since $K_p(m)$ is $p$-local, the left-hand side is equivalent to
$K_p(m)\otimes K(R)$, this non-vanishing result is contradicting the vanishing above, we know $K(R)$ can not be finite.
\end{proof}

\begin{theorem}\label{detectionathighheights}
Let $R$ be a commutative ring spectrum. If $K(R)$ is a finite spectrum,
then $R\simeq 0$.
\end{theorem}

\begin{proof}
Suppose that $K(R)$ is finite. By
Proposition~\ref{Nonfiniteness for nonzero rationalization}, we have
$R_{\mathbb Q}\simeq 0$. Proposition~\ref{chromaticvanishing} then gives $R\simeq 0$.
\end{proof}

\section{Application to Localizing Motives}
\label{Properness of the category of localizing motives}

Our goal in this section is to show that the category of localizing motives
$\mathrm{Mot}^{\mathrm{loc}}_R$ is proper over spectra if and only if $R\simeq 0$.
By Theorem~\ref{detectionathighheights}, it suffices to show that if
$\mathrm{Mot}^{\mathrm{loc}}_R$ is proper over spectra, then $K(R)$ is a finite spectrum.

We first recall the definition of localizing motives following
\cite[Appendix~B]{RamziSosniloWinges2025EveryMotive}.

Let $\mathcal V\in\operatorname{CAlg}(\pls)$. Write
$\mathrm{Mod}_{\mathcal V}^{\mathrm{dbl}}$ for the category of dualizable
$\mathcal V$-modules and internal left adjoints between them.

\begin{definition}
Let $\mathcal E$ be a stable $\infty$-category. A functor
\[
  E\colon\mathrm{Mod}_{\mathcal V}^{\mathrm{dbl}}\longrightarrow\mathcal E
\]
is a $\mathcal V$-localizing invariant if it sends every cofiber sequence
\[
  \mathcal A\longrightarrow\mathcal B\longrightarrow\mathcal B/\mathcal A
\]
with $\mathcal A\to\mathcal B$ fully faithful to a cofiber sequence. We say that
$E$ is finitary if it preserves filtered colimits.
\end{definition}

A morphism $f\colon\mathcal A\to\mathcal B$ in $\mathrm{Mod}_{\mathcal V}^{\mathrm{dbl}}$
is a $\mathcal V$-motivic equivalence if every finitary $\mathcal V$-localizing
invariant sends $f$ to an equivalence. Write $W_{\mathcal V-\mathrm{mot}}$ for the class of $\mathcal V$-motivic equivalence.

\begin{definition}
The category of localizing motives over $\mathcal V$ is defined by
\[
   \mathrm{Mot}^{\mathrm{loc}}_{\mathcal V}
  :=\mathrm{Mod}_{\mathcal V}^{\mathrm{dbl}}[W_{\mathcal V-\mathrm{mot}}^{-1}]
\]
\end{definition}

By \cite[Theorem~B.6]{RamziSosniloWinges2025EveryMotive}, the localization functor
is the universal finitary $\mathcal V$-localizing invariant. From now on, take $\mathcal V=\mathrm{Mod}_R$ for a commutative ring spectrum $R$.
Following \cite[\S~1.6]{Efimov2025Rigidity}, we write
\[
  \mathrm{Mot}^{\mathrm{loc}}_R= \mathrm{Mot}^{\mathrm{loc}}_{\mathrm{Mod}_R}
\]
and denote the localization functor by $U_{\mathrm{loc}} $. Since $U_{\mathrm{loc}}$ is symmetric monoidal, we write the unit object of $\mathrm{Mot}^{\mathrm{loc}}_R$ as
\[
  \mathbf 1_R=U_{\mathrm{loc}}(\mathrm{Mod}_R)
\]

Recall that a symmetric monoidal category $\mathcal C\in\operatorname{CAlg}(\pls)$
is rigid if its unit is compact and the multiplication functor
\[
  \mu\colon\mathcal C\otimes\mathcal C\longrightarrow\mathcal C
\]
admits a colimit-preserving right adjoint which is a $\mathcal C$-bimodule functor
\cite[Definition~1.1]{Efimov2025InverseLimits}. Apply the \cite[Theorem~0.3]{Efimov2025Rigidity} applied to the rigid symmetric monoidal category $\mathrm{Mod}_R$, we get the following:

\begin{theorem}[Efimov]\label{efimovrigidity}
$\mathrm{Mot}^{\mathrm{loc}}_R$ is rigid.
\end{theorem}

\begin{kong}
     By \cite[Proposition~1.3]{Efimov2025InverseLimits}, every rigid symmetric monoidal category $\mathcal C$ is self-dual. Moreover, under this self-duality, the evaluation
functor of such a category is given by the composition:

\begin{equation}\label{evaluationonexternaltensorproducts}
  \begin{tikzcd}[column sep=large, row sep=small]
    \mathrm{ev}\colon\mathcal C\otimes\mathcal C \arrow[r,"\mu"]
      & \mathcal C \arrow[r,"{\operatorname{Map}_{\mathcal C}(\mathbf 1,-)}"]
      & \mathrm{Sp} \\
    X\boxtimes Y \arrow[r,mapsto]
      & X\otimes Y \arrow[r,mapsto]
      & \operatorname{Map}_{\mathcal C}(\mathbf 1,X\otimes Y)
  \end{tikzcd}
\end{equation}

Here $\operatorname{Map}_{\mathcal C}(-,-)$ denotes the mapping spectrum. Recall that a dualizable $\mathcal C\in\pls$ is proper if the evaluation functor is strongly continuous, i.e., its right adjoint preserves colimits.
\end{kong}

\begin{samepage}
\begin{corollary}\label{propernessoflocalizingmotives}
Let $R$ be a commutative ring spectrum. Then the following conditions are equivalent.
\begin{enumerate}[itemsep=0pt]
  \item\label{motivesproper} $\mathrm{Mot}^{\mathrm{loc}}_R$ is proper over $\mathrm{Sp}$.
  \item\label{ktheoryfinite} $K(R)$ is a finite spectrum.
  \item\label{baseringzero} $R\simeq 0$.
  \item\label{motiveszero} $\mathrm{Mot}^{\mathrm{loc}}_R\simeq 0$.
\end{enumerate}
\end{corollary}
\end{samepage}

\begin{proof}
{\hypersetup{linkcolor=black}\ref{motivesproper}~$\Rightarrow$~\ref{ktheoryfinite}}.
Suppose that $\mathrm{Mot}^{\mathrm{loc}}_R$ is proper. By definition,
the evaluation functor is strongly continuous and hence preserves compact objects. By Theorem~\ref{efimovrigidity}, $\mathbf 1_R$ is compact.
Since the external tensor product of two compact objects is compact
\cite[Example~2.5(1) and Proposition~2.9]{RicharzScholbach2025Kunneth},
$\mathbf 1_R\boxtimes\mathbf 1_R$ is compact. Hence its image under
$\mathrm{ev}$ is a finite spectrum. Taking $X=Y=\mathbf 1_R$ in
\eqref{evaluationonexternaltensorproducts}, we obtain
\[
  \begin{aligned}
    \mathrm{ev}(\mathbf 1_R\boxtimes\mathbf 1_R)
    &\simeq \operatorname{Map}_{\mathrm{Mot}^{\mathrm{loc}}_R}
      (\mathbf 1_R,\mathbf 1_R\otimes_R\mathbf 1_R) \\
    &\simeq \operatorname{Map}_{\mathrm{Mot}^{\mathrm{loc}}_R}
      (\mathbf 1_R,U_{\mathrm{loc}}(\operatorname{Perf}(R))) \\
    &\simeq K(\operatorname{Perf}(R))\simeq K(R)
  \end{aligned}
\]

We know the proper will imply that $K(R) \in  \mathrm{Sp}^{\omega}$ i.e $K(R)$ is a finite spectrum.

\smallskip
\noindent{\hypersetup{linkcolor=black}\ref{ktheoryfinite}~$\Rightarrow$~\ref{baseringzero}}.
By Theorem~\ref{detectionathighheights}, we have
$R\simeq 0$.

\smallskip
\noindent{\hypersetup{linkcolor=black}\ref{baseringzero}~$\Rightarrow$~\ref{motiveszero}}.
If $R\simeq 0$, then $\mathrm{Mod}_R\simeq 0$. Since $U_{\mathrm{loc}}$ is a
localizing invariant, we have
\[
  \mathbf 1_R=U_{\mathrm{loc}}(\mathrm{Mod}_R)
  \simeq U_{\mathrm{loc}}(0)\simeq 0
\]
Hence for every $M\in\mathrm{Mot}^{\mathrm{loc}}_R$,
\[
  M\simeq\mathbf 1_R\otimes_R M\simeq 0\otimes_R M\simeq 0
\]
It follows that $\mathrm{Mot}^{\mathrm{loc}}_R\simeq 0$.

\smallskip
\noindent{\hypersetup{linkcolor=black}\ref{motiveszero}~$\Rightarrow$~\ref{motivesproper}}.
The zero category is proper since the right adjoint of its evaluation functor is the unique functor \(\mathrm{Sp}\to 0\), which preserves all colimits.
\end{proof}

\begin{remark}
    When we say that $\mathrm{Mot}^{\mathrm{loc}}_R$ is proper, we mean proper
    over $\mathrm{Sp}$. The subscript $R$ indicates
    that we take motives of $R$-linear categories. It's easy to see that  $\mathrm{Mot}^{\mathrm{loc}}_R$ doesn't admits an $R$-linear structure. Consider the $R= k$ for any field $k$, we have
    $\pi_0\operatorname{End}(\mathbf 1_k)\cong K_0(k)\cong\mathbb Z$.
    Since this group cannot be a $k$-vector space, this shows $\mathrm{Mot}^{\mathrm{loc}}_k$ admits no $k$-linear structure.

   But $\mathrm{Mot}^{\mathrm{loc}}_R$ is $K(R)$-linear, Recall that $\operatorname{End}(\mathbf 1_R)\simeq K(R)$ as commutative ring spectra.We have a canonical colimit-preserving symmetric monoidal functor
\[
  \mathrm{Mod}_{K(R)}\longrightarrow\mathrm{Mot}^{\mathrm{loc}}_R,
  \qquad V\longmapsto V\otimes_{K(R)}\mathbf 1_R
\]
Thus $\mathrm{Mot}^{\mathrm{loc}}_R$ is $K(R)$-linear, with $V$ acting on a motive $M$ by
$(V\otimes_{K(R)}\mathbf 1_R)\otimes_R M$.
It is therefore natural to ask whether the same characterization of properness holds over $\mathrm{Mod}_{K(R)}$.    
    
\end{remark}

The argument in the proof of Corollary~\ref{propernessoflocalizingmotives} no longer applies in this setting, since $K(R)$ is always perfect as a module over itself. We may also ask what happens in the smooth setting. We conclude with two conjectures:\footnote{I call a statement a conjecture if I believe (and hope) it to be true, if it can withstand at least two hours of attack by the best commercial AI model, and, most importantly, if I am convinced that there is some interesting mathematics behind it.}

Let $R$ be a commutative ring spectrum:
\begin{conjecture}\label{relativepropernessofmotives}
 Then $\mathrm{Mot}^{\mathrm{loc}}_R$ is proper over $\mathrm{Mod}_{K(R)}$ if and only if $R\simeq 0$.
\end{conjecture}

\begin{conjecture}\label{smoothnessofmotives}
 Then $\mathrm{Mot}^{\mathrm{loc}}_R$ is smooth over $\mathrm{Sp}$ if and only if $R\simeq 0$.
\end{conjecture}

\clearpage
\printbibliography[heading=bibintoc]

\par\bigskip
\noindent\begin{minipage}{\linewidth}
  \small\raggedright
  {\normalsize\textsc{Xiangrui Shen}}\par\smallskip
  \begin{tabular}{@{}l@{\quad}l@{}}
    \textit{Affiliations} & Fudan University \\
    & Shanghai Institute for Mathematics and Interdisciplinary Sciences \\
    \textit{E-mail} & \href{mailto:xrshen25@m.fudan.edu.cn}{\texttt{xrshen25@m.fudan.edu.cn}}\\
    \textit{URL} & \url{https://mathxray.github.io/}
  \end{tabular}
\end{minipage}
\end{document}